\documentclass[a4paper]{article}
\usepackage{fullpage}
\usepackage{tikz}

\emergencystretch=\maxdimen
\usepackage{enumitem}
\usepackage{amsmath,amssymb,amsfonts,amsthm}

\newtheorem{theorem}{Theorem}

\newtheorem{lemma}[theorem]{Lemma}

\theoremstyle{definition}
\newtheorem{definition}[theorem]{Definition}

\author{Pablo Romero\footnote{Facultad de Ingenier\'ia, Universidad de la Rep\'ublica, Montevideo, Uruguay. E-mail address: \texttt{promero@fing.edu.uy}.\\
Facultad de Ciencias Exactas y Naturales, Universidad de Buenos Aires, Argentina. }}

\date{}

\makeatletter%
\begin{document}

\title{Uniform reliability under dependent failures}

\maketitle

\begin{abstract}\let\thefootnote\relax
We introduce a framework for uniform reliability under dependent component failures. The framework is based on the Marshall-Olkin shock model, in which independent shocks affect subsets of edges. We establish the existence of locally most reliable graphs in both the rare-failure and high-failure probability regimes. For a particular model in which shocks affect pairs of adjacent edges, we characterize all uniformly most $2$-reliable graphs among connected simple graphs with cyclomatic number at most two. Finally, we discuss alternative models of dependent failures and their implications for network design.
\end{abstract}

\renewcommand{\labelitemi}{--}

\section{Introduction}
\label{sec:introduction}

Moore and Shannon~\cite{MooreShannon-1956} proved that arbitrarily reliable computers can be built by using sufficiently many components. This ideal setting is rarely feasible in practice, where network design is subject to budget constraints. Boesch~\cite{Boesch-1986} formalized a reliability maximization problem using the language of graph theory. Let $\mathcal{C}_{n,m}$ be the class of connected simple graphs on $n$ vertices and $m$ edges. Let $G$ be in $\mathcal{C}_{n,m}$ and let $p$ be in $[0,1]$. The \emph{reliability of $G$ at $p$}, denoted $R_G(p)$, is the probability that 
 $G$ remains connected when each edge is independently deleted with probability $1-p$. As $\mathcal{C}_{n,m}$ is finite and nonempty, the following combinatorial optimization problem $(C_p)$ has at least one solution for each fixed value of $p$ in $[0,1]$,
\begin{equation}
(C_p): \, \max_{G \in \mathcal{C}_{n,m}}R_G(p).    
\end{equation}

The graph $G$ is a \emph{uniformly most reliable graph} (UMRG) if for each $H$ in $\mathcal{C}_{n,m}$ and for each $p$ in $[0,1]$ it holds that $R_G(p)\geq R_H(p)$. 
Thus, a UMRG is a globally optimal solution of $(C_p)$ for every $p$ in $[0,1]$. 

Boesch~\cite{Boesch-1986} conjectured that every nonempty class $\mathcal C_{n,m}$ contains a UMRG. Although several UMRGs are known, infinitely many counterexamples to this conjecture have been found~\cite{Brown-2014,Myrvold-1991,RomeroSafe-2026,Romero-2026,Romero2026Networks}; see~\cite{RomeroSurvey-2022} for a survey. Moreover, dependent component failures may lead to suboptimal network design~\cite{Barrera-2015}.

This paper introduces a framework for uniform network reliability under dependent component failures. Section~\ref{problem} introduces locally and uniformly most reliable graphs in this setting. Section~\ref{existence} establishes the existence of locally most reliable graphs. 
Section~\ref{solution} characterizes all uniformly most $2$-reliable graphs $G$ in $\mathcal{C}_{n,m}$ with cyclomatic number at most two, where the cyclomatic number of $G$ is $m-n+1$. Section~\ref{comment} presents concluding remarks.

\section{Model}\label{problem}
Let $G$ be in $\mathcal{C}_{n,m}$ and let $p$ be in $(0,1)$. Define $\lambda=-\ln(p)$. 
Let $\Omega(G)$ be a collection of subsets of $E(G)$. 
Each set $S$ in $\Omega(G)$ represents a shock and is assigned an independent exponentially distributed lifetime with rate $\lambda$. When a shock occurs, all edges in its associated set are deleted. Since different shocks may affect overlapping sets of edges, this model induces dependence among edge failures. For each $t>0$, let $G^{(t)}$ be the graph obtained from $G$ by deleting all edges belonging to shocks that occurred before time $t$. 
A model of dependent failures consists of a collection of shocks $\Omega(G)$ for each graph in $\mathcal{C}_{n,m}$, and is denoted by  
$\Omega = (\Omega(G))_{G\in \mathcal{C}_{n,m}}$. The \emph{$\Omega$-reliability of $G$ at $p$}, denoted by $R_G^{\Omega}(p)$, is the probability that $G^{(1)}$ is connected. 
For each fixed $p$ in $(0,1)$ and each model $\Omega$, we define the following combinatorial optimization problem,
\begin{equation*}
(\Omega_p): \, \max_{G \in \mathcal{C}_{n,m}}R_G^{\Omega}(p).    
\end{equation*}

The probability that a given shock has not occurred before time $t=1$ is $e^{-\lambda}=p$. 
Hence, if an edge $e$ belongs to exactly $n(e)$ shocks, its probability of surviving until  
$t=1$ is $p^{n(e)}$. Observe that $(\Omega_p)$ extends $(C_p)$. Indeed, if we assign to each 
$G$ in $\mathcal{C}_{n,m}$ the collection 
$\Omega(G) = \{\{e\}: e\in E(G)\}$, then edges fail independently with probability $1-p$, 
and we recover $(C_p)$. We now extend the notion of a UMRG to this more general setting. 

\begin{definition}\label{def}
Let $G$ be in $\mathcal{C}_{n,m}$. We say $G$ is \emph{uniformly most $\Omega$-reliable} 
if for every $p$ in $(0,1)$ and for each $H$ in $\mathcal{C}_{n,m}$ it holds that $R_G^{\Omega}(p)\geq R_H^{\Omega}(p)$.
\end{definition}
A uniformly most $\Omega$-reliable graph is globally optimal for $(\Omega_p)$ 
for every $p\in(0,1)$. As in the classical model of independent failures, a uniformly most 
$\Omega$-reliable graph need not exist. In Section~\ref{existence}, we show that locally most $\Omega$-reliable graphs, as defined below, always exist.
\begin{definition}\label{def2}
Let $G$ be in $\mathcal{C}_{n,m}$. We say $G$ is \emph{locally most $\Omega$-reliable near 0 (resp. near $1$)} if for each $H$ in $\mathcal{C}_{n,m}$ there exists $\delta>0$ such that 
for each $p$ in $(0,\delta)$ (resp. $p$ in $(1-\delta,1)$) it holds that 
$R_G^{\Omega}(p)\geq R_H^{\Omega}(p)$. 
\end{definition}
 
\section{Existence of locally most $\Omega$-reliable graphs}\label{existence}
The main result of this section is Theorem~\ref{theorem:main}. Its proof relies on elementary properties of polynomials established in Lemmas~\ref{lemma:polynomials} and \ref{lemma:reliabilitypolynomial}.

\begin{definition}
Let $P$ be a nonempty finite set of polynomials. For $f, g\in P$, we say that \emph{$f$ locally dominates $g$ near $1$}, and write $g \preceq f$, if there exists $\delta>0$ such that for each $x$ in $(1-\delta,1)$ it holds that $g(x)\leq f(x)$. 
\end{definition}

\begin{lemma}\label{lemma:polynomials}
Every nonempty finite set $P$ of polynomials has a dominating polynomial near $1$.
\end{lemma}
\begin{proof}
The relation $\preceq$ is a partial order on $P$. Moreover, if $f$ and $g$ are distinct polynomials in $P$, then $f-g$ has constant sign in some neighborhood of $1$.
Hence, either $f\preceq g$ or $g\preceq f$, thus $\preceq$ is a total order. 
As $P$ is finite and nonempty, it has a maximum element, as required.
\end{proof}

\begin{lemma}\label{lemma:reliabilitypolynomial}
For each nonempty class $\mathcal{C}_{n,m}$, each model $\Omega = (\Omega(G))_{G\in \mathcal{C}_{n,m}}$, and each $G$ in $\mathcal{C}_{n,m}$, the function $R_G^{\Omega}(p)$ is 
a polynomial in $p$.
\end{lemma}
\begin{proof}
Let $G$ be any graph in $\mathcal{C}_{n,m}$ and let $N(G)=|\Omega(G)|$. For each $k$ in $\{0,1,\ldots,N(G)\}$, define $\mathcal{F}_k(G)$ as the family of $k$-element subsets of $\Omega$ whose occurrence leaves $G$ connected, i.e.,
\begin{equation*}
\mathcal{F}_k(G) = \{A: A\subseteq \Omega(G), |A|=k, \, G-\bigcup_{S\in A}S \text{ is connected}\}.
\end{equation*}
Let $c_k(G)=|\mathcal{F}_k(G)|$, and let $X_G$ be the random set of shocks in $\Omega(G)$ that occurred before time $t=1$. 
For each $A$ in $\mathcal{F}_k(G)$, the probability that precisely the shocks in $A$ occurred before time $t=1$ is $\mathbb{P}(X_G=A)=(1-p)^kp^{N(G)-k}$. As the events $\{X_G=A\}$ 
are pairwise disjoint, 
\begin{align*}
R_G^{\Omega}(p) &= \sum_{k=0}^{N(G)}\sum_{A\in \mathcal{F}_k(G)}\mathbb{P}(X_G=A) 
= \sum_{k=0}^{N(G)}c_k(G)(1-p)^kp^{N(G)-k}. \qedhere
\end{align*}
\end{proof}

\begin{theorem}\label{theorem:main}
For each nonempty set $\mathcal{C}_{n,m}$ and each model $\Omega=(\Omega(G))_{G\in \mathcal{C}_{n,m}}$, there exists a locally most $\Omega$-reliable graph near $1$ and a locally most $\Omega$-reliable graph near $0$.   
\end{theorem}
\begin{proof}
Let $\mathcal{C}_{n,m}$ be any nonempty set and let $\Omega=(\Omega(G))_{G\in \mathcal{C}_{n,m}}$ be any model. Define $P=\{R_G^{\Omega}(p): G\in \mathcal{C}_{n,m}\}$. 
By Lemma~\ref{lemma:reliabilitypolynomial}, every element of $P$ is a polynomial. As $\mathcal{C}_{n,m}$ is finite and nonempty, so is $P$. By Lemma~\ref{lemma:polynomials}, 
$P$ has a dominating polynomial near $1$. Hence, there exists $G$ in $\mathcal{C}_{n,m}$ such that $R_G^{\Omega}(p)$ dominates each element of $P$, which means that $G$ is locally most $\Omega$-reliable near $1$. The existence of a locally most $\Omega$-reliable near $0$ follows by an analogous argument.
\end{proof}

\section{Uniformly most 2-reliable graphs}\label{solution}
The choice of $\Omega$ should reflect the underlying failure mechanisms, such as common-cause, cascading, or geographically correlated failures. We consider one of the simplest models of dependent failures. Let $G$ be in $\mathcal{C}_{n,m}$ and let $\Omega^{(2)}(G)$ be the family of all pairs of adjacent edges in $G$. 
Uniformly $\Omega^{(2)}$-reliable graphs will be called \emph{uniformly most $2$-reliable graphs}. We first derive the corresponding reliability polynomial of $G$. 
Let $N(G)=|\Omega^{(2)}(G)|$. Since each pair of adjacent edges has a common vertex, 
$N(G)=\sum_{v\in V(G)}\binom{d_G(v)}{2}$, where $d_G(v)$ is the degree of vertex $v$ in $G$. For each $k$ in $\{0,1,\ldots,N(G)\}$, let $c_k(G)$ be the number of $k$-element subsets of $\Omega^{(2)}(G)$ whose occurrence leaves $G$ connected (the $k$ shocks need not be disjoint). By Lemma~\ref{lemma:reliabilitypolynomial}, 
\begin{equation*}
R_G^{(2)}(p) = \sum_{k=0}^{N(G)}c_k(G)(1-p)^kp^{N(G)-k}.   
\end{equation*}

In this section, we characterize all uniformly most $2$-reliable graphs in nonempty classes $\mathcal{C}_{n,m}$
 whose cyclomatic number is at most two. 
\begin{lemma}\label{lemma:hand}
Each $G$ in $\mathcal{C}_{n,m}$ satisfies $N(G)\geq 2m-n$, with 
equality if and only if each vertex in $G$ has degree $1$ or $2$.
\end{lemma}
\begin{proof}
Let $G$ be in $\mathcal{C}_{n,m}$. Then,
\begin{equation*}
N(G)=\sum_{v\in V(G)}\binom{d_G(v)}{2}\geq \sum_{v\in V(G)}(d_G(v)-1)=2m-n,    
\end{equation*}
where the last step follows from the handshaking lemma. Equality holds if and only if 
every vertex of $G$ has degree $1$ or $2$. 
\end{proof}

\begin{theorem}\label{theorem:corank0or1}
For each integer $n$ such that $n\geq 3$, the following assertions hold.
\begin{enumerate}[label={(\MakeLowercase{\Roman*})}]
\item\label{it1} The path $P_n$ is the only uniformly most $2$-reliable graph in $\mathcal{C}_{n,n-1}$.
\item\label{it2} The $n$-cycle $C_n$ is the only uniformly most $2$-reliable graph in $\mathcal{C}_{n,n}$.
\end{enumerate}
\end{theorem}
\begin{proof}
Let $G$ be any graph in $\mathcal{C}_{n,n-1} \cup \mathcal{C}_{n,n}$. 
Removing two or more edges disconnects $G$. Hence, any nonempty collection of shocks disconnects $G$ and $c_k(G)=0$ for every $k\geq 1$. Consequently, $R_G^{(2)}(p) = p^{N(G)}$. We prove the two assertions separately.
\begin{enumerate}[label={(\MakeLowercase{\Roman*})}]
\item Let $G$ be in $\mathcal{C}_{n,n-1}$. By Lemma~\ref{lemma:hand},  $N(G)\geq n-2$, with equality if and only if every vertex of $G$ has degree $1$ or $2$. As $G$ is a tree, this occurs if and only if $G=P_n$. Thus, for every $p\in (0,1)$ and every $G$ in $\mathcal{C}_{n,n-1}-\{P_n\}$, 
$R_{P_n}^{(2)}(p)=p^{n-2}>p^{N(G)}=R_G^{(2)}(p)$. Therefore, $P_n$ is the only uniformly most $2$-reliable graph in $\mathcal{C}_{n,n-1}$.
\item Let $G$ be in $\mathcal{C}_{n,n}$. By Lemma~\ref{lemma:hand},  
$N(G)\geq n$, with equality if and only if every vertex of $G$ has degree $1$ or $2$. 
As $G\in \mathcal{C}_{n,n}$, this occurs if and only if $G=C_n$. 
Thus, for every $p\in (0,1)$ and every $G$ in $\mathcal{C}_{n,n}-\{C_n\}$, 
$R_{C_n}^{(2)}(p)=p^{n}>p^{N(G)}=R_G^{(2)}(p)$. Therefore, $C_n$ is the only uniformly most $2$-reliable graph in $\mathcal{C}_{n,n}$. \qedhere
\end{enumerate}
\end{proof}

We now characterize all uniformly most $2$-reliable graphs in $\mathcal{C}_{n,n+1}$. A $\theta$-graph is a simple graph consisting of 3 internally disjoint parallel paths with common endpoints. A barbell graph consists of two vertex-disjoint cycles connected by a path. Lemma~\ref{lemma:hand2} will be useful.

\begin{lemma}\label{lemma:hand2}
Each $G$ in $\mathcal{C}_{n,n+1}$ satisfies  
$N(G)\geq n+4$, with equality if and only if $G$ is either a $\theta$-graph 
or a barbell graph.
\end{lemma}
\begin{proof}
Let $G$ be any graph in $\mathcal{C}_{n,n+1}$. 
Let $n_1$ be the number of vertices of $G$ with degree $1$, and 
let $S$ be the set of vertices of $G$ whose degree is at least $2$. 
As $G$ is connected, it has no isolated vertices, so $n=n_1+|S|$. 
For each $v$ in $S$ define $x_v=d_G(v)-2$. By the handshaking lemma, 
\begin{equation*}
2(n+1)=n_1+\sum_{v\in S}(x_v+2)=n_1+\sum_{v\in S}x_v + 2|S| = n_1+\sum_{v\in S}x_v+2(n-n_1). 
\end{equation*}
Hence, $\sum_{v\in S}x_v = n_1+2$. Consequently, 
\begin{align*}
N(G)&=\sum_{v\in S}\binom{x_v+2}{2} = 
\frac{1}{2}\sum_{v\in S}(x_v+1)(x_v+2) = 
\frac{1}{2}\sum_{v\in S}(x_v^2+3x_v+2)\\
&= \frac{1}{2}(\sum_{v\in S}x_v^2 + 3(n_1+2)+2(n-n_1)) = n+3+\frac{n_1}{2}+\frac{1}{2}\sum_{v\in S}x_v^2\\
&\geq n+3 + \frac{n_1}{2}+\frac{1}{2}\sum_{v\in S}x_v = n+4+n_1\geq n+4,
\end{align*}
where we used that $x_v^2\geq x_v$ since each $x_v$ is a nonnegative integer. 
Equality holds if and only if $n_1=0$ and 
$x_v\in \{0,1\}$ for every $v$ in $S$. As $\sum_{v\in S}x_v=n_1+2$, 
this is equivalent to having exactly two vertices of degree $3$ while 
 all remaining vertices having degree $2$. To characterize such graphs, let $H$ be the multigraph obtained from $G$ by suppressing all vertices of degree $2$. As $G$ is connected, so is $H$, which has precisely two vertices, each of degree $3$. Therefore, $H$ either consists of $2$ vertices joined by three parallel edges or a loop at each vertex and an edge joining them. As $G$ is a subdivision of $H$, we conclude that $G$ is either a $\theta$-graph or a barbell graph.
\end{proof}

The $2$-core of a connected graph $G$ is the subgraph obtained by repeatedly deleting vertices of degree $1$.
\begin{lemma}\label{lemma:structure}
Every graph $G$ in $\mathcal{C}_{n,n+1}$ satisfies $c_1(G)\leq 6$, with equality if and only if $G$ is a $\theta$-graph with trees attached to its vertices.
\end{lemma}
\begin{proof}
Let $G$ be in $\mathcal C_{n,n+1}$. Its $2$-core is either a $\theta$-graph, two cycles sharing exactly one vertex, or a barbell graph. Since every edge outside its $2$-core is a bridge, no shock involving such an edge contributes to $c_1(G)$. Thus, attaching trees to the vertices of the $2$-core does not change $c_1(G)$. If $G$ consists of two cycles sharing exactly one vertex, then $c_1(G)=4$. If it is a barbell graph, then $c_1(G)=0$. Finally, suppose  
$G$ is a $\theta$-graph. On the one hand, removing any two edges incident to a vertex of degree $2$ disconnects the graph. On the other hand, removing any two of the three edges incident to either of its two vertices of degree $3$ leaves the graph connected. 
Thus, there are exactly six shocks whose occurrence preserves connectivity, and $c_1(G)=6$. 
The lemma follows.  
\end{proof}

We are now ready to characterize all uniformly most $2$-reliable graphs in $\mathcal{C}_{n,n+1}$.
\begin{theorem}
A graph in $\mathcal{C}_{n,n+1}$ is uniformly most $2$-reliable if and only if 
it is a $\theta$-graph.
\end{theorem}
 \begin{proof}
Let $G$ be any graph in $\mathcal{C}_{n,n+1}$ and $p \in (0,1)$. 
Any two distinct shocks delete at least three edges. 
As removing three or more edges from $G$ disconnects it, $c_k(G)=0$ for every $k\geq 2$, and
\begin{equation*}
R_G^{(2)}(p)=p^{N(G)}+c_1(G)(1-p)p^{N(G)-1} = p^{N(G)-1}(p+c_1(G)(1-p)).    
\end{equation*}
Now, let $\theta$ be any $\theta$-graph in $\mathcal{C}_{n,n+1}$. By Lemmas~\ref{lemma:hand2} and \ref{lemma:structure}, respectively,
\begin{align*}
R_G^{(2)}(p) &= p^{N(G)-1}(p+c_1(G)(1-p)) \leq p^{N(\theta)-1}(p+c_1(G)(1-p))\\
&\leq p^{N(\theta)-1}(p+c_1(\theta)(1-p)) = R_{\theta}^{(2)}(p),
\end{align*}
Equality in the first inequality holds if and only if $N(G)=N(\theta)$, 
which, by Lemma~\ref{lemma:hand2}, occurs if and only if $G$ is either a $\theta$-graph or a barbell graph. Equality in the second inequality holds if and only if $c_1(G)=6$, 
which, by Lemma~\ref{lemma:structure}, occurs if and only if $G$ is a $\theta$-graph 
with trees attached to its vertices. Therefore, equality throughout holds if and only if $G$ is a $\theta$-graph. The theorem follows.
 \end{proof}

\clearpage
\section{Concluding remarks}\label{comment}
A framework for uniform network reliability under dependent failures based on the Marshall-Olkin shock model is introduced. In applications, the choice of $\Omega$ should reflect 
the underlying failure mechanisms, such as common-cause, cascading, geographical, or intentional failures. Assuming a common failure rate $\lambda$ for all shocks (equivalently, a common survival probability $p$ at time $1$) allows us to define uniform reliability through a single parameter (see Definition~\ref{def}). However, in practical applications, components may have different failure rates.

Although we have focused on edge failures, this framework also accommodates vertex failures and more general stochastic binary systems~\cite{Cancela-2022}. As a first step, 
we studied uniform reliability in one of the simplest models of dependent failures, 
in which shocks affect pairs of adjacent edges. This model introduces local dependence between edge failures while retaining enough combinatorial structure to allow exact characterizations. It thus provides a natural extension of the classical model of independent failures. 

It is known that UMRGs are almost regular~\cite{Boesch-1986}. Since graphs in $\mathcal{C}_{n,m}$ minimizing $N(G)$ are almost regular, we conjecture that every uniformly most $2$-reliable graph is also almost regular. The $n$-cycle is both a UMRG and a uniformly most $2$-reliable graph. Although all $\theta$-graphs are uniformly most $2$-reliable, only the balanced one, whose path lengths are as equal as possible, is a UMRG (see \cite{RomeroSurvey-2022}). These results illustrate the sensitivity of network design to the failure model, in agreement with previous observations~\cite{Barrera-2015}.


\begin{thebibliography}{99}

\bibitem{MooreShannon-1956}
E. Moore and C. Shannon,
Reliable circuits using less reliable relays,
Journal of the Franklin Institute,
262 (1956), 191--208.

\bibitem{Boesch-1986}
F. Boesch,
On unreliability polynomials and graph connectivity in reliable network synthesis,
Journal of Graph Theory,
10 (1986), 339--352.

\bibitem{Brown-2014}
J. Brown and D. Cox,
Nonexistence of optimal graphs for all terminal reliability,
Networks,
63 (2014), 146--153.

\bibitem{Myrvold-1991}
W. Myrvold, K. Cheung, L. Page and J. Perry,
Uniformly-most reliable networks do not always exist,
Networks,
21 (1991), 417--419.

\bibitem{RomeroSafe-2026}
P. Romero and M. Safe,
Nonexistence of uniformly most reliable graphs of least corank,
Discrete Applied Mathematics,
380 (2026), 407--419.

\bibitem{Romero-2026}
P. Romero,
Most reliable graphs with reduced corank,
Discrete Applied Mathematics,
379 (2026), 855--871.

\bibitem{Romero2026Networks}
P. Romero,
Infinitely Many Counterexamples to Conjectures by Boesch and Ath-Sobel,
Networks,
87 (2026), 247--256.

\bibitem{RomeroSurvey-2022}
P. Romero,
Uniformly optimally reliable graphs: A survey,
Networks,
80 (2022), 466--481.

\bibitem{Barrera-2015}
J. Barrera, H. Cancela and E. Moreno,
Topological optimization of reliable networks under dependent failures,
Operations Research Letters,
43 (2015), 132--136.

\bibitem{Cancela-2022}
H. Cancela, L. Murray, F. Robledo, P. Romero and P. Sartor,
On the reliability estimation of stochastic binary systems,
International Transactions in Operational Research,
29 (2022), 1688--1722.

\end{thebibliography}
\end{document}